\documentclass[12pt,reqno]{amsart}

\usepackage{a4wide}
\usepackage[utf8]{inputenc}
\usepackage[T1]{fontenc}
\usepackage[english]{babel}

\usepackage{amsmath, amsfonts, amsthm, mathtools, mathrsfs, dsfont}
\allowdisplaybreaks
\numberwithin{equation}{section}

\usepackage{enumitem}

\usepackage{hyperref}
\hypersetup{
    colorlinks=true,
    linkcolor=blue,
    citecolor=black,
    urlcolor=cyan
}

\theoremstyle{plain}
\newtheorem{theorem}{Theorem}[section]
\newtheorem{lemma}[theorem]{Lemma}
\newtheorem{proposition}[theorem]{Proposition}
\newtheorem{corollary}[theorem]{Corollary}
\newtheorem{conjecture}[theorem]{Conjecture}

\theoremstyle{definition}

\newtheorem{example}[theorem]{Example}

\theoremstyle{remark}
\newtheorem{remark}[theorem]{Remark}

\newcommand{\R}{\mathbb{R}}
\newcommand{\N}{\mathbb{N}}

\newcommand{\Z}{\mathbb{Z}}
\newcommand{\C}{\mathbb{C}}

\newcommand{\1}{\mathds{1}}

\newcommand{\dd}{\mathop{}\!\mathrm{d}}

\newcommand{\dist}{\operatorname{dist}}

\renewcommand{\epsilon}{\varepsilon}



\begin{document}

\title[Quantitative Sampling Inequalities and Irregular Gabor Frames]{Quantitative Sampling Inequalities and Irregular Gabor Frames with Applications to the Asymmetric Hyperbolic Secant}
\author{Jules Gagnaire}
\address{Institut de Math\'ematiques de Bordeaux, Universit\'e de Bordeaux, 351 Cours de la Lib\'eration, 33405 Talence, France}
\email{jules.gagnaire@math.u-bordeaux.fr}

\begin{abstract}
    We study Gabor systems over products $\Lambda\times\Gamma$. We give a sufficient condition for such a system to be a frame, with explicit frame bounds. The condition involves the values of the window on the translates of $\Lambda$ and the largest gap of $\Gamma$, and it requires no smoothness of the window, only some decay. For the asymmetric hyperbolic secant, it applies to every relatively separated set $\Lambda$ with bounded gaps, as soon as the gaps of $\Gamma$ are small enough. This gives frames that the theorem of Baranov and Belov does not cover, since there $\Gamma$ is a lattice, and it is a first step towards their conjecture. The proof relies on a sampling inequality for measures in Paley--Wiener spaces. This inequality extends a result of Gröchenig with better constants, and it also holds for functions that are not band-limited.
\end{abstract}

\maketitle

\section{Introduction}

In this paper, we establish quantitative frame estimates for Gabor systems indexed by products of two irregular sets. Our approach relies on new sampling inequalities for measures, which apply to Paley--Wiener spaces as well as to a broader class of functions. This allows us to obtain explicit frame bounds under mild assumptions on the window, without requiring any smoothness. In particular, for the asymmetric hyperbolic secant, we obtain new families of Gabor frames beyond the semi-regular setting covered by existing characterizations.

Recall that a sequence $\{f_n\}_{n\in I}$ in a Hilbert space $H$ is a \emph{frame}, in the sense of Duffin and Schaeffer \cite{DuffinSchaeffer}, if there exist $A,B>0$ such that
\[
    A\|f\|^2 \le \sum_{n\in I} |\langle f,f_n\rangle|^2 \le B\|f\|^2, \qquad f\in H.
\]
The constants $A$ and $B$ are the \emph{frame bounds}. On the one hand, these bounds measure how stable the system is. On the other hand, a function $f$ can be recovered from its coefficients $\langle f,f_n\rangle$ by the frame algorithm.

Among the most important structured families of frames are Gabor systems, which are generated from a single function by means of translations and modulations. More precisely, given a window $g\in L^2(\R)$ and a discrete set $\Delta\subset\R^2$, the associated \emph{Gabor system} is
\[
    \mathcal{G}(g,\Delta)
    \coloneqq
    \bigl\{
    x\mapsto e^{2\pi i \gamma x}g(x+\lambda)
    \,:\,
    (\lambda,\gamma)\in\Delta
    \bigr\}.
\]
When $\mathcal{G}(g,\Delta)$ forms a frame for $L^2(\R)$, it is called a \emph{Gabor frame}. The frame properties of $\mathcal{G}(g,\Delta)$ depend in a subtle way on both the time-frequency set $\Delta$ and the choice of the window $g$, and understanding this interplay is a central problem in Gabor analysis.
We refer to the books \cite{christensen2002introduction} and \cite{grochenig2001foundations} for the theory of Gabor frames.

Our focus here is on two complementary aspects of the theory: on the one hand, we seek to characterize the pairs $(g,\Delta)$ for which $\mathcal{G}(g,\Delta)$ is a frame for $L^2(\R)$; on the other hand, we aim to obtain quantitative estimates for the corresponding frame bounds. While density conditions often provide sharp answers to the first question, they do not generally yield explicit estimates for the frame bounds. Such estimates are particularly desirable for irregular configurations, where the geometry of the time-frequency set may have a substantial impact on the stability of the resulting representation.

When $\Delta=a\Z\times b\Z$ is a lattice, these questions are rather well understood. Explicit frame bounds go back to Daubechies, Grossmann and Meyer \cite{DaubechiesGrossmannMeyer1986} (see also Heil and Walnut \cite{HeilWlanut1989} and Daubechies \cite{daubechies1990}). The lattices that give a frame are known for many windows: the Gaussian (Lyubarskii and Seip \cite{Lyubarskii1992,Seip1992}), the symmetric hyperbolic secant (Janssen and Strohmer \cite{JANSSEN2002259}), totally positive functions (Gröchenig, Romero and Stöckler \cite{Grochenig2013,GrochenigRomeroStockler2018,Grochenig2023}), and rational functions (Belov, Kulikov and Lyubarskii \cite{BelovKulikovLyubarskii2023}). For the Gaussian and the symmetric hyperbolic secant, Borichev, Gröchenig and Lyubarskii \cite{BorichevGrochenigLyubarskii2010} obtained frame bounds near the critical density.

A related question is the stability of Gabor frames under perturbations of the underlying lattice. This problem has been investigated by Sun and Zhou \cite{SunZhou1999} for lattice perturbations and by Feichtinger and Sun \cite{FeichtingerSun2006} for windows belonging to the Feichtinger algebra. Closely related stability questions for complete and minimal Gaussian Gabor systems have been addressed by Ascensi, Lyubarskii and Seip \cite{AscensiLyubarskiiSeip2009} and by Omari \cite{Omari2020}.

The next step, which is the main setting of this paper, is to consider $\Delta=\Lambda\times\Gamma$, the product of two irregular sets. When the set $\Gamma$ of modulations is still a lattice, exact characterizations in terms of the lower Beurling density
\[
    D^-(\Lambda) \coloneqq\liminf_{r\to\infty}\ \inf_{x\in\R}\frac{\#\bigl(\Lambda\cap[x,x+r)\bigr)}{r} ,
\]
are known for several windows (see e.g. Casazza and Christensen \cite{CasazzaChristensen2003}, Gröchenig, Romero and Stöckler \cite{GrochenigRomeroStockler2018}, Baranov and Belov \cite{baranov2024}, Belov, Kulikov and Lyubarskii \cite{BelovKulikovLyubarskiiCauchy}, Ulanovskii and Zlotnikov \cite{UlanovskiiZlotnikov2025}). Most of those papers do not provide frame bounds. For compactly supported windows, this gap was filled by Gröchenig \cite[Corollary 2]{Grochenig1993}, who also considered the case where both $\Lambda$ and $\Gamma$ are irregular.

For a general set $\Delta\subset\R^2$, the known results are expressed in terms of the lower Beurling density of $\Delta$
\[
    D^-(\Delta)\coloneqq\liminf_{r\to\infty}\ \inf_{z\in\R^2}\frac{\#\bigl(\Delta\cap(z+[0,r)^2)\bigr)}{r^2} .
\]
Christensen, Deng and Heil \cite{Christensen1999} and Ramanathan and Steger \cite{ramanathan1995} showed that $\Delta$ must be relatively separated with $D^-(\Delta)\ge1$. In the opposite direction, for a large class of windows, Feichtinger and Gröchenig \cite{Feichtinger1989} proved that every sufficiently dense set gives a frame. However, exact characterizations are known for very few windows, most notably for the Gaussian, where a separated set $\Delta$ gives a frame if and only if $D^-(\Delta)>1$ (Lyubarskii \cite{Lyubarskii1992}, Seip \cite{Seip1992}, Seip and Wallstén \cite{SeipWallsten1992}). Little is known about frame bounds, except for the results of Sun and Zhou \cite{SunZhou2001} and of Feichtinger and Sun \cite{FeichtingerSun2007}, which require stronger density conditions.

There is thus a substantial gap between the results available for regular or semi-regular Gabor systems and those available for genuinely irregular ones. Even for product sets, explicit frame estimates are generally obtained under restrictive assumptions on the window or under density assumptions in both the time and frequency variables. Our aim is to provide a quantitative criterion that allows both factors of the product set to be irregular and that requires no smoothness of the window.

\smallskip

Our main result provides a sufficient condition on both the window $g$ and the two irregular sets $\Lambda,\Gamma$ under which $\mathcal{G}(g,\Lambda\times\Gamma)$ is a Gabor frame. Moreover, we obtain corresponding upper and lower frame bounds.

A set $\Gamma\subset\R$ is \emph{$\delta$-separated} if
\[
    |\gamma-\gamma'|\ge\delta, \qquad \gamma \neq \gamma'\in\Gamma,
\]
and \emph{relatively separated} if it is a finite union of separated sets. A set $\Gamma=\{\gamma_k\}_{k\in\Z}$, indexed in increasing order and unbounded above and below, is \emph{$\omega_\Gamma$-relatively dense} if its \emph{maximal gap}
\[
    \omega_\Gamma \coloneqq \sup_{k\in\Z}(\gamma_{k+1}-\gamma_k)
\]
is finite. We then also say that $\Gamma$ is \emph{relatively dense}. For a function $h$ on $\R$, a discrete set $\Lambda\subset\R$ and $x\in\R$, we write
\[
    \|h\|_{\ell^2(x+\Lambda)} \coloneqq \Bigl(\sum_{\lambda \in \Lambda} |h(x+\lambda)|^2\Bigr)^{1/2},
\]
and we denote by $tg$ the function $t\mapsto tg(t)$. We obtain the following theorem.

\begin{theorem}\label{thm:main_frame_intro}
    Let $\Lambda\subset\R$ be a discrete set, and let $\Gamma\subset\R$ be $\delta^\Gamma$-separated and $\omega_\Gamma$-relatively dense. Let $g\in L^2(\R)$ be such that
    \[
        \inf_{x\in\R}\|g\|_{\ell^2(x+\Lambda)}>0 \qquad\text{and}\qquad \sup_{x\in\R}\|g\|_{\ell^2(x+\Lambda)}<\infty .
    \]
    If
    \[
        s(g,\Lambda) \coloneqq \sup_{x\in\R}\,\frac{\|tg\|_{\ell^2(x+\Lambda)}}{\|g\|_{\ell^2(x+\Lambda)}} < \frac{1}{2\,\omega_\Gamma} ,
    \]
    then $\mathcal{G}(g,\Lambda\times\Gamma)$ is a frame for $L^2(\R)$, with frame bounds given by
    \[
        A = \frac{1}{\omega_\Gamma}\,\inf_{x}\|g\|_{\ell^2(x+\Lambda)}^2\ \left(1-2\omega_\Gamma\,s(g,\Lambda)\right)^2, \quad 
        B = \frac{1}{\delta^\Gamma}\,\sup_{x}\|g\|_{\ell^2(x+\Lambda)}^2\ \left(1+2\omega_\Gamma\,s(g,\Lambda)\right)^2.
    \]
\end{theorem}

The quantity $s(g,\Lambda)$ can be interpreted as a uniform measure of the spatial localization of the window along translates of $\Lambda$. The condition in Theorem \ref{thm:main_frame_intro} thus expresses a trade-off between the spatial localization of the window and the maximal gap of the modulation set: the more localized the window is, the larger the admissible gaps in $\Gamma$ may be.
The main novelty of this theorem is that both sets $\Lambda$ and $\Gamma$ can be irregular while no smoothness is assumed on $g$. Note that we actually prove slightly stronger frame bounds (see Theorem \ref{thm:main_frame}).

This theorem recovers a result of Gröchenig \cite[Corollary 2]{Grochenig1993} in the particular case of a compactly supported window. It also recovers a result of Ghosh and Selvan \cite[Theorem 2.4]{GhoshSelvan2025} in the lattice case.

We now turn to the asymmetric hyperbolic secant
\begin{equation}\label{eq:sec_hyperbolic}
    g(x) \coloneqq \bigl(e^{-cx} + e^{dx}\bigr)^{-1}, \qquad c,d\in\C,\ \operatorname{Re} c>0,\ \operatorname{Re} d>0.
\end{equation}

For this window, the frame property is known for semi-regular sets. Baranov and Belov \cite{baranov2024} proved that $\mathcal{G}(g, \Lambda\times \Z)$ is a frame for $L^2(\R)$ if and only if $D^-(\Lambda)>1$, for every separated set $\Lambda \subset \R$. Their proof uses sampling in the shift-invariant space generated by $g$ and small Fock spaces. They conjectured the following.

\begin{conjecture}[Baranov, Belov]\label{conj:baranov_belov}
    Let $g$ be given by \eqref{eq:sec_hyperbolic} and let $\Delta\subset\R^2$ be separated. Then $\mathcal{G}(g, \Delta)$ is a frame for $L^2(\R)$ if and only if $D^-(\Delta)>1$.
\end{conjecture}

Theorem \ref{thm:main_frame_intro} applies to the asymmetric hyperbolic secant, and to a large class of sets:

\begin{theorem}\label{thm:secant_intro}
    Let $g$ be given by \eqref{eq:sec_hyperbolic}, and let $\Lambda\subset\R$ be relatively separated and relatively dense. Then for every $\delta^\Gamma$-separated and $\omega_\Gamma$-relatively dense set $\Gamma\subset\R$ with
    \[
        \omega_\Gamma<\frac{1}{2s(g,\Lambda)},
    \]
    the system $\mathcal{G}(g,\Lambda\times\Gamma)$ is a frame for $L^2(\R)$, with the frame bounds $A$ and $B$ of Theorem \ref{thm:main_frame_intro}.
\end{theorem}

Although our criterion does not reach the critical density predicted by the Baranov--Belov conjecture, it removes the requirement that the modulation set be a lattice. In particular, it establishes the frame property for genuinely irregular product sets and, in contrast to qualitative density characterizations, provides explicit estimates for the corresponding frame bounds. It also extends to cases not covered by known results \cite{baranov2024, UlanovskiiZlotnikov2025, SunZhou2001}.

For instance, let $c=1$, $d=4$, and let $\Lambda$ and $\Gamma$ be the two perturbed lattices
\[
    \Lambda=\{n+u_n\}_{n\in\Z} \quad \text{and} \quad \Gamma=\{0.2\,k+v_k\}_{k\in\Z},
\]
with $|u_n|\le0.1$ and $|v_k|\le0.05$. Then $\mathcal{G}(g,\Lambda\times\Gamma)$ is a frame for $L^2(\R)$, with frame bounds $A\ge0.232$ and $B\le10.81$ (Example \ref{ex:secant_jitter}).

As another example, let $c=3$, $d=4$, and let $\Lambda$ be the union of two translates of a lattice,
\[
    \Lambda=\frac95\Z\cup\bigl(\frac95\Z+\frac15\bigr).
\]
Then $\mathcal{G}(g,\Lambda\times\Gamma)$ is a frame for every separated set $\Gamma$ with gaps at most $0.59$ (Example \ref{ex:secant_union}).

\smallskip

The main analytical ingredient of our approach is a quantitative sampling inequality for measures. Although motivated by the study of irregular Gabor frames, this inequality is of independent interest. It provides explicit sampling constants for Paley--Wiener spaces in terms of local upper and lower bounds on the mass of the measure, and extends to a class of functions that need not be band-limited.

We define
\[
    D^-_\mu(h)\coloneqq\inf_{x\in\R} \frac{\mu([x,x+h))}{h}\quad \text{and} \quad D^+_\mu(h)\coloneqq\frac{\sup_{x\in\R}\mu([x,x+h))}{h}.
\]
In the case of the Paley--Wiener space, our result specializes to the following:

\begin{theorem}\label{thm:sampling_intro}
    Let $\tau,h>0$ with $2\tau h<1$, and let $\mu$ be a positive and locally finite Borel measure on $\R$ such that
    \[
        h\,D^-_\mu(h)>0 \qquad\text{and}\qquad h \,D^+_\mu(h)<\infty .
    \]
    Then, for every $f\in PW_\tau$,
    \[
        D^-_\mu(h)\,(1-2\tau h)^2\,\|f\|_{L^2}^2
        \le \int_\R|f(x)|^2\dd\mu(x)
        \le D^+_\mu(h)\,(1+2\tau h)\,\|f\|_{L^2}^2 .
    \]
\end{theorem}

The lower bound is new while the upper bound is due to Donoho and Logan \cite{DonohoLogan}.
The existence of a lower bound was previously established by Ortega-Cerdà \cite{OretegaSamplingMeasure} (see also \cite{OrtegaSeipFourierFrame}, \cite{Lindholm2000}), but with no explicit constant. The condition $2\tau h<1$ cannot be replaced by $2\tau h<c$ with $c>1$ (Remark \ref{rem:ortega_cerda}). In Section \ref{sec:sampling} we prove this lower bound with a better constant.

\medskip

The paper is organized as follows. In Section \ref{sec:preliminaries} we introduce some notion and preliminaries. In Section \ref{sec:sampling} we prove quantitative sampling results, whose proofs are based on Wirtinger's and Bernstein's inequalities. We first prove a sampling inequality for measures with respect to an arbitrary partition of the real line (Theorem \ref{thm:sampling_partition}). We then specialize it to Paley--Wiener spaces, which gives Theorem \ref{thm:sampling_intro}. We also recover Gr\"ochenig's sampling theorem for relatively dense sets, and we compare our upper bound with the Donoho--Logan theorem. In Section \ref{sec:gabor} we turn to Gabor systems. We first discuss the assumptions on the window and their relation to the density. We then prove Theorem \ref{thm:main_frame}, which implies Theorem \ref{thm:main_frame_intro}, by applying the sampling inequality of Section \ref{sec:sampling}. Finally, in Section \ref{sec:appli_secant} we apply the main theorem to the asymmetric hyperbolic secant. We give explicit frame bounds for perturbed lattices and for a union of two translated lattices.

\section{Preliminaries}\label{sec:preliminaries}

\subsection{Paley--Wiener spaces}

For any function $f \in L^1(\R) \cap L^2(\R)$, we define the Fourier transform with the following normalization:
\[
    \mathcal{F}(f)(\xi)\coloneqq\hat{f}(\xi) = \int_{\R} f(x) e^{-2\pi i x \xi} \dd x.
\]
This transformation extends to $L^2(\R)$ in a standard way and satisfies $\|f\|_{L^2(\R)} = \|\hat{f}\|_{L^2(\R)}$.

An entire function $F \colon \C \to \C$ is said to be of \emph{exponential type} at most $\tau > 0$ if there exists a constant $C > 0$ such that $|F(z)| \le C e^{\tau |z|}$ for all $z \in \C$.

For $\tau > 0$, the \emph{Paley--Wiener} space of index $\tau$ is
\[
    PW_\tau = \left\{ f \in L^2(\R) \mid \operatorname{supp} \hat{f} \subset [-\tau, \tau] \right\}.
\]
By the Paley--Wiener theorem, any function $f \in PW_\tau$ extends to the complex plane as an entire function of exponential type at most $2\pi\tau$, given by
\[
    f(z) = \int_{-\tau}^{\tau} \hat{f}(\xi) e^{2\pi i z \xi} \dd\xi, \qquad z \in \C.
\]
Differentiating this representation gives Bernstein's inequality:
\begin{equation}\label{eq:bernstein}
    \|f'\|_{L^2} \le 2\pi \tau \|f\|_{L^2},\qquad f \in PW_\tau.
\end{equation}

\subsection{Densities of sets}\label{subsec:densities_of_sets}

Let $\mu$ be a positive and locally finite Borel measure on $\R$. For $\omega > 0$, the \emph{lower and upper local densities} are
\[
    D_\mu^-(\omega) \coloneqq \inf_{x \in \R} \frac{1}{\omega}\,\mu([x, x+\omega)), \qquad D_\mu^+(\omega) \coloneqq \sup_{x \in \R} \frac{1}{\omega}\,\mu([x, x+\omega)).
\]
The \emph{lower and upper Beurling densities} of $\mu$ are
\[
    D^-(\mu) \coloneqq \liminf_{\omega \to \infty} D_\mu^-(\omega) , \qquad D^+(\mu) \coloneqq \limsup_{\omega \to \infty} D_\mu^+(\omega) .
\]
For a discrete set $\Lambda \subset \R$, we apply these definitions to $\delta_\Lambda \coloneqq \sum_{\lambda\in\Lambda}\delta_\lambda$ and write $D_{\Lambda}^\pm(\omega)$ and $D^\pm(\Lambda)$. The number $\omega D^+_\Lambda(\omega)$ is the largest number of points of $\Lambda$ in a half-open interval of length $\omega$.

We use the notions of $\delta$-separated, relatively separated and relatively dense sets, and the maximal gap $\omega_\Lambda$, as defined in the introduction. If $\Lambda$ is $\delta$-separated, a half-open interval of length $\omega$ contains at most $\lfloor \omega/\delta\rfloor+1$ points of $\Lambda$. A set $\Lambda$ is relatively separated if and only if $D^+_{\Lambda}(1) < \infty$. If $\Lambda$ is relatively dense, then $\sup_{x \in \R} \dist(x, \Lambda) = \omega_\Lambda / 2$.

\begin{lemma}\label{lem:rel_dense_density}
    Let $\Lambda \subset \R$ be a discrete set. Then $\Lambda$ is relatively dense if and only if $D^-(\Lambda) > 0$, and in this case
    \[
        D^-(\Lambda) \ge \frac{1}{\omega_\Lambda}.
    \]
\end{lemma}

\begin{proof}
    Assume that $\Lambda$ is relatively dense, and fix $q > \omega_\Lambda$. Any $[y, y+q)$ meets $\Lambda$. Let $r > q$. For every $y \in \R$, the interval $[y, y+r)$ contains the $\lfloor r/q \rfloor$ pairwise disjoint intervals $[y+(j-1)q,\ y+jq)$, $1 \le j \le \lfloor r/q \rfloor$, each of which contains at least one point of $\Lambda$. Hence $\delta_\Lambda([y,y+r)) \ge \lfloor r/q \rfloor$ for every $y$, so that
    \[
        D^-_\Lambda(r) \ge \frac{1}{r}\,\lfloor r/q \rfloor
        \qquad\text{and}\qquad
        D^-(\Lambda) = \liminf_{r \to \infty} D^-_\Lambda(r) \ge \frac 1q .
    \]
    Letting $q \downarrow \omega_\Lambda$ gives $D^-(\Lambda) \ge 1/\omega_\Lambda > 0$.

    Conversely, if $\Lambda$ is not relatively dense, then $\sup_{x} \dist(x, \Lambda) = \infty$. Consequently, for every $r>0$, there exists $z$ with $\Lambda \cap [z - r/2, z + r/2) = \emptyset$, whence $D_\Lambda^-(r) = 0$. Hence $D^-(\Lambda) = 0$.
\end{proof}

Throughout the paper, whenever a set is written $\Gamma = \{\gamma_k\}_{k \in \Z}$ together with a bound on the gaps $\gamma_{k+1} - \gamma_k$, it is understood that $\Gamma$ is relatively dense in the above sense.

\subsection{Sampling in Paley--Wiener spaces}

A set $\Gamma\subset\R$ is a \emph{sampling set} for $PW_\tau$ if there exist $A,B>0$ such that
\begin{equation}\label{eq:sampling}
    A\|f\|_{L^2}^2 \le \sum_{\gamma\in\Gamma}|f(\gamma)|^2 \le B\|f\|_{L^2}^2, \qquad f\in PW_\tau .
\end{equation}
This is equivalent to the fact that $\{e^{2\pi i \gamma x}\}_{\gamma \in \Gamma}$ is a frame for $L^2(-\tau, \tau)$. Landau \cite{landau1967necessary} and Beurling \cite{beurling1989balayage} characterized sampling sets in $PW_\tau$.

\begin{theorem}[Beurling, Landau]\label{thm:beurling}
    Let $\tau>0$ and $\Gamma \subset \R$ be a separated set. If $D^-(\Gamma)>2\tau$, then $\Gamma$ is a sampling set for $PW_\tau$.

    Conversely, if $\Gamma$ is a sampling set for $PW_\tau$, then $D^-(\Gamma) \ge 2\tau$.
\end{theorem}

A positive and locally finite Borel measure $\mu$ on $\R$ is a \emph{sampling measure} for $PW_\tau$ if there exist $A, B > 0$ such that
\begin{equation}\label{eq:def_sampling_measure}
    A \|f\|_{L^2}^2 \le \int_{\R} |f(x)|^2 \dd\mu(x) \le B \|f\|_{L^2}^2, \qquad f \in PW_\tau .
\end{equation}
Ortega-Cerdà \cite{OretegaSamplingMeasure, OrtegaSeipFourierFrame} characterized sampling measures, see \cite[Section 3, Proposition]{OrtegaSeipFourierFrame}.

\begin{theorem}[Ortega-Cerdà, Seip]\label{thm:ortega_cerda}
    Let $\tau>0$. A positive and locally finite Borel measure $\mu$ on $\R$ is a sampling measure for $PW_\tau$ if and only if the following two conditions hold:
    \begin{enumerate}
        \item there exists $\omega>0$ such that $D_\mu^+(\omega) < +\infty$;
        \item for every sufficiently small $\omega > 0$, there exists $\nu > 0$ such that $\Lambda_\mu(\omega, \nu)$ is a sampling set for $PW_\tau$, where
        \[
            \Lambda_\mu(\omega, \nu) = \left\{ k\omega \mid k \in \mathbb{Z}, \, \mu([k\omega, (k+1)\omega)) \ge \nu \right\}.
        \]
    \end{enumerate}
\end{theorem}

Since $\Lambda_\mu(\omega,\nu)\subset\omega\Z$ is separated, Theorem \ref{thm:beurling} shows that condition (2) holds if $D^-(\Lambda_\mu(\omega,\nu))>2\tau$, and that it implies $D^-(\Lambda_\mu(\omega,\nu))\ge2\tau$.

The upper bound in \eqref{eq:def_sampling_measure} is given by the Donoho--Logan Theorem \cite{DonohoLogan}.

\begin{theorem}[Donoho--Logan] \label{thm:donoho_logan}
    Let $\tau, h > 0$ and let $\mu$ be a positive and locally finite Borel measure on $\R$. For any $f \in PW_{\tau}$,
    \[
        \int_{\R} |f(x)|^2 \dd\mu(x) \le \left( 1 + 2\tau h \right) D_\mu^+(h)\int_{\R} |f(x)|^2 \dd x.
    \]
\end{theorem}

\section{Quantitative sampling bounds}\label{sec:sampling}

\subsection{A sampling inequality for measures}

Gröchenig \cite{Grochenig1992, Grochenig1993} gave a quantitative form of the lower bound in \eqref{eq:sampling}: he cuts $\R$ into intervals, applies Wirtinger's inequality on each half interval and concludes with Bernstein's inequality. We state his argument for measures, with a partition of $\R$ that can be chosen freely. Since Bernstein's inequality is the only place where band-limitation is used, we state it for functions that satisfy this inequality, without band-limitation.

Let
\begin{equation}\label{eq:def_W}
    \mathcal{W}^-(x) = \left( \sqrt{1 - \left(1 - \frac{\pi^2}{12}\right) x^2} - \frac{\pi x}{2\sqrt{3}} \right)^2, \qquad x \in (0,1).
\end{equation}
It is non-increasing on $(0,1)$, and
\begin{equation}\label{eq:majoration_W}
    (1-x)^2 \le \mathcal{W}^-(x)\le \frac{12}{\pi^2}(1-x)^2,\qquad x\in(0,1).
\end{equation}
We also set
\begin{equation}\label{eq:def_W_plus}
    \mathcal{W}^+(x) = \left(1 + \frac{\pi x}{2\sqrt{3}}\right)^2 \le (1+x)^2, \qquad x>0.
\end{equation}

Let $\mathcal{P} = \{I_k\}_{k\in\Z}$ be a partition of $\R$ into bounded intervals $I_k = [m_k - r_k,\ m_k + r_k)$. For a positive and locally finite Borel measure $\mu$ on $\R$ we set
\[
    D^-_\mu(\mathcal{P}) \coloneqq \inf_{k\in\Z} \frac{\mu(I_k)}{|I_k|}, \qquad D^+_\mu(\mathcal{P}) \coloneqq \sup_{k\in\Z} \frac{\mu(I_k)}{|I_k|}.
\]

\begin{theorem}\label{thm:sampling_partition}
    Let $\tau>0$, let $\mathcal{P}=\{I_k\}_{k\in\Z}$ with $I_k=[m_k-r_k,\ m_k+r_k)$ be a partition of $\R$ into bounded intervals, and let $\mu$ be a positive and locally finite Borel measure on $\R$ with $D^-_\mu(\mathcal{P})>0$. Assume that, for every $k\in\Z$, there exists $\rho_k \in [0, r_k]$ such that
    \begin{equation}\label{eq:concentration}
        \mu\bigl(I_k \setminus [m_k - \rho_k,\ m_k + \rho_k]\bigr) = 0,
    \end{equation}
    and let $r \coloneqq \sup_{k}(r_k+\rho_k)$. Let $f\in L^2(\R)$ be absolutely continuous on every bounded interval, with $f'\in L^2(\R)$ and
    \begin{equation}\label{eq:bernstein_f}
        \|f'\|_{L^2} \le 2\pi\tau\,\|f\|_{L^2} .
    \end{equation}
    If $4\tau r < 1$, then
    \[
        D^-_\mu(\mathcal{P})\,\mathcal{W}^-(4\tau r)\,\|f\|_{L^2}^2 \ \le\ \int_{\R} |f(x)|^2 \dd\mu(x) \ \le\ D^+_\mu(\mathcal{P})\,\mathcal{W}^+(4\tau r)\,\|f\|_{L^2}^2 .
    \]
\end{theorem}

By Bernstein's inequality \eqref{eq:bernstein}, a function $f\in PW_\tau$ satisfies \eqref{eq:bernstein_f}. Consequently, Theorem \ref{thm:sampling_partition} applies to every $f\in PW_\tau$.

\begin{remark}
    Condition \eqref{eq:concentration} says that, on each $I_k$, the measure $\mu$ is carried by the interval of radius $\rho_k$ around the center $m_k$, and $r_k+\rho_k$ bounds the distance from this mass to the endpoints of $I_k$. The choice $\rho_k = r_k$ is always possible and gives $r= \sup_k |I_k|$. If $\mu$ restricted to each $I_k$ is a point mass at $m_k$, one can take $\rho_k = 0$, and $r = \frac12\sup_k|I_k|$. By \eqref{eq:majoration_W} and \eqref{eq:def_W_plus}, the lower bound is at least $D^-_\mu(\mathcal{P})\bigl(1-4\tau r\bigr)^2\|f\|_{L^2}^2$ and the upper bound is at most $D^+_\mu(\mathcal{P})\bigl(1+4\tau r\bigr)^2\|f\|_{L^2}^2$. When $D^+_\mu(\mathcal{P})=\infty$, the upper bound says nothing, but the lower bound still holds.
\end{remark}

The proof uses the following version of Wirtinger's inequality.

\begin{lemma}[Wirtinger's inequality {\cite[182]{hardy1952inequalities}}] \label{lem:ineq_wirtinger}
    Let $[a, b]$ be an interval in $\mathbb{R}$. Let $u$ be a real-valued absolutely continuous function on $[a, b]$ such that $u(a) = 0$ or $u(b)=0$, and $u' \in L^2(a, b)$. Then
    \[
        \int_{a}^{b} u(x)^2 \dd x \le \frac{4(b-a)^2}{\pi^2} \int_{a}^{b} u'(x)^2 \dd x.
    \]
\end{lemma}

We first use it on one interval.

\begin{lemma}\label{lem:one_interval}
    Let $a<b$ and $t\in[a,b]$, and let $r>0$ be such that $t-a\le r$ and $b-t\le r$. Let $f$ be absolutely continuous on $[a,b]$ with $f'\in L^2(a,b)$, and let $u \coloneqq |f|-|f(t)|$. Then
    \[
        \|u\|_{L^2(a,b)} \le \frac{2r}{\pi}\,\|f'\|_{L^2(a,b)}
        \qquad\text{and}\qquad
        \int_a^b |u(x)| \dd x \le \frac{r}{\sqrt{3}}\,(b-a)^{1/2}\,\|f'\|_{L^2(a,b)} .
    \]
\end{lemma}

\begin{proof}
    The function $u$ is absolutely continuous, $u(t)=0$, and $|u'| \le |f'|$ almost everywhere. Wirtinger's inequality on $[a,t]$ and on $[t,b]$ gives
    \[
        \|u\|_{L^2(a,b)}^2 \le \frac{4}{\pi^2} \max\bigl((t-a)^2, (b-t)^2\bigr) \|f'\|_{L^2(a,b)}^2 \le \frac{4r^2}{\pi^2} \|f'\|_{L^2(a,b)}^2 .
    \]
    For the second inequality, we have $|u(t - q)| \le \int_{0}^{q} |f'(t - y)| \dd y$ for $0\le q\le t-a$. Integrating in $q$, then applying Fubini's theorem and the Cauchy--Schwarz inequality, we get
    \[
        \int_{a}^{t} |u(x)| \dd x \le \int_{0}^{t-a} |f'(t - y)|\,(t-a - y) \dd y \le \left(\frac{(t-a)^3}{3}\right)^{1/2} \|f'\|_{L^2(a,t)}.
    \]
    The same computation on $[t, b]$ gives the same bound with $b-t$. Adding the two bounds and applying the Cauchy--Schwarz inequality in $\R^2$ gives
    \[
        \int_{a}^b |u(x)| \dd x \le \left(\frac13\bigl((t-a)^3+(b-t)^3\bigr)\right)^{1/2}\|f'\|_{L^2(a,b)},
    \]
    which gives the second inequality.
\end{proof}

The next lemma is the theorem for point evaluations.

\begin{lemma}\label{lem:sampling_points}
    Let $\tau$, $\mathcal{P}$ and $f$ be as in Theorem \ref{thm:sampling_partition}. For $k\in\Z$, let $t_k \in [m_k-r_k,\ m_k+r_k]$, and let $r>0$ be such that, for every $k\in\Z$,
    \begin{equation}\label{eq:tk_position}
        t_k - (m_k - r_k) \le r \qquad\text{and}\qquad (m_k + r_k) - t_k \le r .
    \end{equation}
    If $4\tau r<1$, then
    \[
        \mathcal{W}^-(4\tau r)\,\|f\|_{L^2}^2 \ \le\ \sum_{k\in\Z}|I_k|\,|f(t_k)|^2 \ \le\ \mathcal{W}^+(4\tau r)\,\|f\|_{L^2}^2 .
    \]
\end{lemma}

\begin{proof}
    Let $X \coloneqq \|f\|_{L^2}$ and $Y \coloneqq \|f'\|_{L^2}$, so that $Y \le 2\pi\tau X$ by \eqref{eq:bernstein_f}. We may assume $X>0$. Let
    \[
        V^2 \coloneqq X^{-2} \sum_{k}|I_k|\,|f(t_k)|^2 .
    \]
    We have to prove that
    \[
        \mathcal{W}^-(4\tau r)\le V^2\le\mathcal{W}^+(4\tau r).
    \]

    Fix $k$, and let $u(x) \coloneqq |f(x)| - |f(t_k)|$ for $x\in I_k$. By \eqref{eq:tk_position}, Lemma \ref{lem:one_interval} gives
    \begin{equation}\label{eq:bound_u_k}
        \|u\|_{L^2(I_k)} \le \frac{2r}{\pi}\, \|f'\|_{L^2(I_k)}
        \qquad\text{and}\qquad
        \int_{I_k} |u(x)| \dd x \le \frac{r}{\sqrt{3}}\,|I_k|^{1/2}\,\|f'\|_{L^2(I_k)} .
    \end{equation}
    Moreover,
    \begin{equation}\label{eq:identity_cell}
        \|f\|_{L^2(I_k)}^2 = \int_{I_k} \bigl(u(x) + |f(t_k)|\bigr)^2 \dd x
        = \|u\|_{L^2(I_k)}^2 + 2 |f(t_k)| \int_{I_k} u(x) \dd x + |I_k|\, |f(t_k)|^2.
    \end{equation}

    For the upper bound, we integrate $|f(t_k)| = |f(x)| - u(x)$ over $I_k$ and use the Cauchy--Schwarz inequality and \eqref{eq:bound_u_k}. We get
    \[
        |I_k|^{1/2}\,|f(t_k)| \le \|f\|_{L^2(I_k)} + \frac{r}{\sqrt{3}}\,\|f'\|_{L^2(I_k)} .
    \]
    By Minkowski's inequality in $\ell^2(\Z)$,
    \[
        V X \le X + \frac{r}{\sqrt3}\,Y \le \Bigl(1 + \frac{2\pi\tau r}{\sqrt{3}}\Bigr)X,
    \]
    that is $V^2 \le \mathcal{W}^+(4\tau r)$.

    For the lower bound, we use \eqref{eq:bound_u_k} in the identity \eqref{eq:identity_cell}. It gives
    \[
        \|f\|_{L^2(I_k)}^2 \le \frac{4r^2}{\pi^2} \|f'\|_{L^2(I_k)}^2 + \frac{2r}{\sqrt{3}}\, |I_k|^{1/2}|f(t_k)|\, \|f'\|_{L^2(I_k)} + |I_k|\, |f(t_k)|^2.
    \]
    We sum over $k$, apply the Cauchy--Schwarz inequality to the cross term and divide by $X^2$:
    \[
        1 \le \frac{4r^2}{\pi^2}\frac{Y^2}{X^2} + \frac{2r}{\sqrt{3}}\, V\, \frac{Y}{X} + V^2
        \le 16\tau^2 r^2  + \frac{4\pi\tau r}{\sqrt{3}}\, V + V^2.
    \]
    Solving this inequality gives $V \ge \sqrt{\mathcal{W}^-(4\tau r)}$.
\end{proof}

\begin{proof}[Proof of Theorem \ref{thm:sampling_partition}]
    Let $k\in\Z$ and $J_k \coloneqq [m_k-\rho_k,\ m_k+\rho_k]$. Since $D^-_\mu(\mathcal{P})>0$ we have $\mu(I_k)>0$, and by \eqref{eq:concentration} the measure $\mu|_{I_k}$ is carried by $J_k$. Since $|f|^2$ is continuous, the mean value theorem gives $t_k \in J_k$ such that
    \[
        \int_{I_k} |f(x)|^2 \dd\mu(x) = \mu(I_k)\, |f(t_k)|^2 .
    \]
    Summing over $k$ and using $D^-_\mu(\mathcal{P})|I_k| \le \mu(I_k) \le D^+_\mu(\mathcal{P})|I_k|$, we obtain
    \[
        D^-_\mu(\mathcal{P}) \sum_{k}|I_k|\,|f(t_k)|^2 \ \le\ \int_{\R} |f(x)|^2 \dd\mu(x) \ \le\ D^+_\mu(\mathcal{P}) \sum_{k}|I_k|\,|f(t_k)|^2 .
    \]
    Since $|t_k - m_k| \le \rho_k \le r_k$ and $r_k + \rho_k \le r$, the points $t_k$ satisfy \eqref{eq:tk_position}. Lemma \ref{lem:sampling_points} concludes the proof.
\end{proof}

\subsection{Application in Paley--Wiener spaces}\label{subsec:PW_cases}

We start with a general measure, with no concentration assumption. The next lemma turns an integral against $\mu$ into an integral against the Lebesgue measure.

\begin{lemma}\label{lem:change_variable}
    Let $\mu$ be a positive and locally finite Borel measure on $\R$, and let $h,m>0$ be such that $\mu((x,x+h])\ge m$ for every $x\in\R$. Then there exists a non-decreasing function $Q\colon\R\to\R$ such that $Q(t)\to\pm\infty$ as $t\to\pm\infty$,
    \[
        Q(t+m)-Q(t)\le h, \qquad t\in\R,
    \]
    and, for every Borel function $\varphi\colon\R\to[0,\infty]$,
    \begin{equation}\label{eq:change_variable}
        \int_\R \varphi(x)\dd\mu(x) = \int_\R \varphi(Q(t))\dd t .
    \end{equation}
\end{lemma}

\begin{proof}
    Let $F(x) \coloneqq \mu((0,x])$ for $x\ge0$ and $F(x)\coloneqq-\mu((x,0])$ for $x<0$. The function $F$ is non-decreasing and right-continuous, and $F(b)-F(a)=\mu((a,b])$ for $a<b$. Since $F(x+h)-F(x)\ge m$, we have $F(x)\to\pm\infty$ as $x\to\pm\infty$. Therefore,
    \[
        Q(t)\coloneqq\inf\{x\in\R \,:\, F(x)\ge t\}
    \]
    is finite for every $t\in\R$, and $Q$ is non-decreasing. Since $F$ is right-continuous, $F(Q(t))\ge t$. Hence, for all $x,t\in\R$,
    \begin{equation}\label{eq:Q_F}
        Q(t)\le x \iff t\le F(x) .
    \end{equation}
    It follows that $Q(t)\to\pm\infty$ as $t\to\pm\infty$, and that $Q^{-1}((a,b])=(F(a),F(b)]$ for $a<b$. The length of this interval is $\mu((a,b])$. Consequently, the measure $A\mapsto|Q^{-1}(A)|$ and $\mu$ are equal on the intervals $(a,b]$, hence on all Borel sets. This is \eqref{eq:change_variable}.

    Finally,
    \[
        F(Q(t)+h)\ge F(Q(t))+m\ge t+m,
    \]
    hence
    \[
        Q(t+m)\le Q(t)+h
    \]
    by \eqref{eq:Q_F}.
\end{proof}

\begin{corollary}\label{cor:frame_quantitative}
    Let $\tau, h >0$ with $2\tau h < 1$, and let $\mu$ be a positive and locally finite Borel measure on $\R$ with $D_\mu^-(h)>0$. Then
    \[
        D_\mu^-(h)\, \mathcal{W}^-(2\tau h)\, \|f\|_{L^2}^2 \le \int_{\R} |f(x)|^2 \dd\mu(x), \qquad f\in PW_\tau .
    \]
\end{corollary}

\begin{proof}
    Let $m\coloneqq hD^-_\mu(h)$, so that $\mu([x,x+h))\ge m$ for every $x\in\R$. By dominated convergence, $\mu((x,x+h])$ is the limit of $\mu([x+\epsilon,x+h+\epsilon))$ as $\epsilon\to0^+$, which gives $\mu((x,x+h])\ge m$. Let $Q$ be the function of Lemma \ref{lem:change_variable}, and let $f\in PW_\tau$. By \eqref{eq:change_variable},
    \[
        \int_\R|f(x)|^2\dd\mu(x) = \int_\R|f(Q(t))|^2\dd t = \int_0^m\sum_{k\in\Z}|f(Q(x+km))|^2\dd x .
    \]
    Fix $x\in[0,m)$ and let $t_k\coloneqq Q(x+km)$. The sequence $(t_k)_{k\in\Z}$ is non-decreasing, $t_k\to\pm\infty$ as $k\to\pm\infty$, and $t_{k+1}-t_k\le h$. Let
    \[
        I_k\coloneqq\Bigl[\frac{t_{k-1}+t_k}{2},\ \frac{t_k+t_{k+1}}{2}\Bigr) .
    \]
    Some of these intervals may be empty, and the other ones form a partition of $\R$. Each of them has length at most $h$, and $t_k$ is at distance at most $\frac h2$ from its two endpoints. By Bernstein's inequality \eqref{eq:bernstein}, we can apply Lemma \ref{lem:sampling_points} to $f$ and this partition, with $r=\frac h2$. We get
    \[
        \sum_{k\in\Z}|f(t_k)|^2 \ge \frac1h\sum_{k\in\Z}|I_k|\,|f(t_k)|^2 \ge \frac{1}{h}\,\mathcal{W}^-(2\tau h)\,\|f\|_{L^2}^2 .
    \]
    Integrating over $x\in[0,m)$ gives the result, since $\frac mh=D^-_\mu(h)$.
\end{proof}

By \eqref{eq:majoration_W}, Corollary \ref{cor:frame_quantitative} gives the lower bound of Theorem \ref{thm:sampling_intro}. The upper bound is Theorem \ref{thm:donoho_logan}, since $D^+_\mu(h)=\frac1h\sup_{x}\mu([x,x+h))$.

\begin{remark}\label{rem:ortega_cerda}
    Corollary \ref{cor:frame_quantitative} agrees with Theorem \ref{thm:ortega_cerda}. Let $\nu \coloneqq h D_\mu^-(h)$. Every interval $[kh, (k+1)h)$ has mass at least $\nu$, hence $\Lambda_\mu(h, \nu)=h\Z$. This set has density $\frac1h$, which is larger than $2\tau$ when $2\tau h<1$; therefore it is a sampling set for $PW_\tau$ by Theorem \ref{thm:beurling}.

    The condition $2\tau h<1$ cannot be replaced by $2\tau h<c$ with $c>1$. Assume that $2\tau h>1$, and let $\mu=\sum_{k\in\Z}\delta_{hk}$. Then $D^-_\mu(h)=\frac1h>0$. Let $\varepsilon\coloneqq\tau-\frac{1}{2h}>0$, let $\psi\in PW_\varepsilon$ with $\psi\neq0$, and let
    \[
        f(x)\coloneqq\sin\Bigl(\frac{\pi x}{h}\Bigr)\psi(x) .
    \]
    The function $f$ is in $L^2(\R)$, since $\psi$ is. Moreover
    \[
        \operatorname{supp}\hat f\subset\Bigl[-\varepsilon-\tfrac1{2h},\ \varepsilon+\tfrac1{2h}\Bigr]=[-\tau,\tau],
    \]
    hence $f\in PW_\tau$. Moreover $f\neq0$ and $f(hk)=0$ for every $k\in\Z$. Consequently, $\int_\R|f|^2\dd\mu=0$, and no inequality $c\,\|f\|_{L^2}^2\le\int_\R|f|^2\dd\mu$ with $c>0$ holds on $PW_\tau$.
\end{remark}

We now give special cases of Theorem \ref{thm:sampling_partition}. The theorem applies for instance to measures of the form
\[
    \mu =  \varphi\dd x + \sum_{i\in\Z} \alpha_i\, \delta_{\beta_i},
\]
where $\varphi \ge 0$ is locally integrable, $\alpha_i > 0$ and $\{\beta_i\}_{i\in\Z}$ is a discrete set. Condition \eqref{eq:concentration} holds as soon as $\varphi = 0$ almost everywhere on $I_k \setminus [m_k-\rho_k,\ m_k+\rho_k]$ and no $\beta_i$ lies in this set.

Another special case is Gröchenig's theorem. Let $\Gamma = \{\gamma_k\}_{k\in\Z}$ be relatively dense with maximal gap $\omega$, and let
\[
    m_k \coloneqq \frac14\bigl(\gamma_{k-1}+2\gamma_k+\gamma_{k+1}\bigr), \qquad r_k \coloneqq \frac14\bigl(\gamma_{k+1}-\gamma_{k-1}\bigr),
\]
so that
\[
    I_k = [m_k - r_k,\ m_k + r_k) = \bigl[\frac12\bigl(\gamma_{k-1}+\gamma_k\bigr),\ \frac12\bigl(\gamma_k+\gamma_{k+1}\bigr)\bigr)
\]
and $|I_k| = \frac12\bigl(\gamma_{k+1}-\gamma_{k-1}\bigr)$. We apply Theorem \ref{thm:sampling_partition} to the measure $\mu = \sum_k |I_k|\,\delta_{\gamma_k}$, with $\rho_k = |\gamma_k - m_k|$.

\begin{corollary}[Gröchenig {\cite[Theorem 4]{Grochenig1993}}]\label{cor:grochenig_thm4}
    Let $\tau>0$ and let $\Gamma = \{\gamma_k\}_{k\in\Z}$ be $\omega$-relatively dense, with $\omega < \frac{1}{2\tau}$. Then, for every $f\in PW_\tau$,
    \[
        \mathcal{W}^-(2\tau\omega)\,\|f\|_{L^2}^2 \le \sum_{k\in\Z} \frac12\bigl(\gamma_{k+1}-\gamma_{k-1}\bigr)\,|f(\gamma_k)|^2 \le \mathcal{W}^+(2\tau\omega)\,\|f\|_{L^2}^2 .
    \]
\end{corollary}

Gröchenig states the bounds $(1-2\tau\omega)^2$ and $(1+2\tau\omega)^2$. By \eqref{eq:majoration_W} and \eqref{eq:def_W_plus}, the constants $\mathcal{W}^-(2\tau\omega)$ and $\mathcal{W}^+(2\tau\omega)$ are better, on both sides.

We now compare the upper bound of Corollary \ref{cor:grochenig_thm4} with the Donoho--Logan Theorem \ref{thm:donoho_logan}, applied to $\mu = \sum_k |I_k|\,\delta_{\gamma_k}$. We give one example where the Donoho--Logan Theorem gives a better constant, and one example where our constant is better.

If we only know the maximal gap $\omega$ of $\Gamma$, we have $D^+_\mu(h) \le 1+\frac{\omega}{h}$ for every $h>0$. With this bound, the best constant given by the Donoho--Logan Theorem is $\bigl(1+\sqrt{2\tau\omega}\bigr)^2$, while Corollary \ref{cor:grochenig_thm4} gives $\bigl(1+\frac{\pi}{\sqrt3}\tau\omega\bigr)^2$, which is smaller for every $\omega<\frac{1}{2\tau}$. But for a given set $\Gamma$, $D^+_\mu(h)$ can be much smaller than $1+\frac{\omega}{h}$.

\begin{example}\label{ex:comparison_donoho_logan}
    Let $0<\zeta<1$, $\gamma_{2k} = k(1+\zeta)$ and $\gamma_{2k+1} = \gamma_{2k}+1$, so that the gaps of $\Gamma$ are alternately $1$ and $\zeta$, and $\omega=1$. Corollary \ref{cor:grochenig_thm4} gives the constant $\bigl(1+\frac{\pi}{\sqrt3}\tau\bigr)^2$. With $h=\zeta$ and $h=1+\zeta$, the Donoho--Logan Theorem gives the constant
    \[
        \min\Bigl(\frac{1+\zeta}{2\zeta}+(1+\zeta)\tau,\ 1+2(1+\zeta)\tau\Bigr).
    \]
    It is smaller than our constant, except when $\zeta$ is close to $1$ and $\tau$ very small.
\end{example}

When $\Gamma$ has clusters of close points separated by large gaps, the bound $D^+_\mu(h) \le 1+\frac{\omega}{h}$ is almost reached, and our constant is better.

\begin{example}\label{ex:dl_worst_case}
    Let $\tau,\omega > 0$ with $\tau\omega<\frac12$, let $0 < q \le \frac{\omega}{7}$, and let $n \in \N$ be such that $nq \ge \sqrt{2\omega/\tau}+\omega$. Let $\Gamma = \{\gamma_k\}_{k\in\Z}$ be the set whose gaps $\gamma_{k+1}-\gamma_k$ are periodic and, on one period, are: one gap $q$ followed by one gap $\omega$, then two gaps $q$ followed by one gap $\omega$, and so on, up to $n$ gaps $q$ followed by one gap $\omega$. The maximal gap of $\Gamma$ is $\omega$. Corollary \ref{cor:grochenig_thm4} gives the constant $\bigl(1+\frac{\pi}{\sqrt3}\tau\omega\bigr)^2$. For every $h>0$, the constant $(1+2\tau h)D^+_\mu(h)$ of the Donoho--Logan Theorem is at least
    \[
        \min\Bigl(4,\ \bigl(1+\sqrt{2\tau(\omega-q)}\bigr)^2\Bigr),
    \]
    which is larger than our constant.
\end{example}

\section{Gabor frames}\label{sec:gabor}

\subsection{The assumptions on the window}

We use two Wiener amalgam spaces, introduced by Feichtinger \cite{Feichtinger1980}. The space $W=W(L^\infty, \ell^1)$ is the space of measurable functions $g \colon \R \to \C$ such that
\[
    \|g\|_{W} \coloneqq \sum_{k \in \Z} \sup_{x \in [0, 1]} |g(x + k)| < \infty ,
\]
and $W_0 = W(C, \ell^1)$ is the closed subspace of continuous functions in $W$. The space $W(L^\infty,\ell^2)$ is the space of measurable functions $g$ such that
\[
    \|g\|_{W(L^\infty,\ell^2)} \coloneqq \Bigl(\sum_{k \in \Z} \sup_{x \in [0, 1]} |g(x + k)|^2\Bigr)^{1/2} < \infty .
\]
For $g\in W$, we have $\|g\|_{W(L^\infty,\ell^2)} \le \|g\|_W$, $\sup_{x\in\R}|g(x)| \le \|g\|_{W}$ and $\|g\|_{L^2} \le \|g\|_W$.

We use the notation $\|h\|_{\ell^2(x+\Lambda)}$ of the introduction. Let $\Lambda$ be relatively separated. For $x\in\R$ and $k\in\Z$, at most $D^+_\Lambda(1)$ points $x+\lambda$ lie in $[k,k+1)$. Therefore, for every $h\in W(L^\infty,\ell^2)$,
\begin{equation}\label{eq:amalgam_bound}
    \sup_{x\in\R}\|h\|_{\ell^2(x+\Lambda)}^2 \le D^+_\Lambda(1)\,\|h\|_{W(L^\infty,\ell^2)}^2 .
\end{equation}

Let $g$ be a measurable function and let $\Lambda\subset\R$ be a discrete set. The hypothesis
\[
    \inf_{x}\|g\|_{\ell^2(x+\Lambda)}>0
\]
is a density condition on $\Lambda$, as the next proposition shows. It is also necessary: if $\mathcal{G}(g,\Lambda\times\Gamma)$ is a frame for $L^2(\R)$, then $\sum_{\lambda\in\Lambda}|g(x+\lambda)|^2$ is bounded below and above by positive constants for almost every $x\in\R$ \cite[Proposition 4.3]{CasazzaChristensen2003}.

\begin{proposition}\label{prop:sigma_rel_dense}
    Let $\Lambda \subset \R$ be relatively separated and let $g \in W_0$ vanish nowhere. Then
    \[
        \inf_{x}\|g\|_{\ell^2(x+\Lambda)}^2>0 \iff \Lambda \text{ is relatively dense} \iff D^-(\Lambda)>0,
    \]
    and in that case
    \begin{equation}\label{eq:sigma_lower_geom}
        \inf_{x}\|g\|_{\ell^2(x+\Lambda)}^2 \ge \Bigl( \min_{|t| \le \omega_\Lambda/2} |g(t)| \Bigr)^2 > 0 .
    \end{equation}
\end{proposition}

\begin{proof}
    The second equivalence is Lemma \ref{lem:rel_dense_density}.

    Assume that $\Lambda$ is relatively dense. Since $|g|$ is continuous and does not vanish, the right-hand side of \eqref{eq:sigma_lower_geom} is positive. For $x \in \R$, there exists $\lambda_0 \in \Lambda$ with $|x+\lambda_0| \le \omega_\Lambda/2$. Keeping only this term gives \eqref{eq:sigma_lower_geom}.

    Conversely, assume that $\Lambda$ is not relatively dense. For every $x\in\R$ and $k\in\Z$, at most $D^+_\Lambda(1)$ points $x+\lambda$ lie in $[k,k+1)$. Hence, for every $\rho>0$ and every $x \in \R$,
    \begin{equation}\label{eq:queue_uniforme}
        \sum_{\substack{\lambda \in \Lambda \\ |x+\lambda| \ge \rho}} |g(x+\lambda)|^2 \le D^+_\Lambda(1)\Bigl(\sum_{|k| \ge \lfloor \rho \rfloor} \sup_{[k,k+1]}|g|\Bigr)^2 ,
    \end{equation}
    and the right-hand side tends to $0$ as $\rho \to \infty$. Since $\sup_x \dist(x,\Lambda) = \infty$, for every $\rho>0$ there exists $y\in \R$ with $|\lambda - y| > \rho$ for all $\lambda \in \Lambda$. Taking $x = -y$, every term of the sum satisfies $|x+\lambda|>\rho$; hence $\inf_{x}\|g\|_{\ell^2(x+\Lambda)}^2$ is bounded by the right-hand side of \eqref{eq:queue_uniforme}. Letting $\rho \to \infty$ gives $\inf_{x}\|g\|_{\ell^2(x+\Lambda)}^2=0$.
\end{proof}

\begin{remark}
    The assumption that $g$ vanishes nowhere cannot be removed: if $g$ is continuous, not identically zero and supported in $[0,1/2]$, and $\Lambda = \Z$, then for $x \in (1/2,1)$ no point $x+n$ lies in $[0,1/2]$, and therefore $\inf_{x}\|g\|_{\ell^2(x+\Z)}^2=0$.
\end{remark}

When $\inf_{x}\|g\|_{\ell^2(x+\Lambda)}^2>0$, we set
\begin{equation}\label{eq:def_s}
    s(g,\Lambda) \coloneqq \sup_{x\in\R}\ \|g\|_{\ell^2(x+\Lambda)}^{-1}\,\|tg\|_{\ell^2(x+\Lambda)} ,
\end{equation}
where $tg$ is the function $t\mapsto tg(t)$.

\begin{lemma}\label{lem:bounds_s}
    Let $\Lambda\subset\R$ be relatively separated, and let $g$ be a measurable function such that $\inf_{x}\|g\|_{\ell^2(x+\Lambda)}^2>0$.
    \begin{enumerate}
        \item For every $R>0$,
        \[
            s(g,\Lambda)^2 \le R^2 + D^+_\Lambda(1)\,\Bigl(\inf_{x}\|g\|_{\ell^2(x+\Lambda)}^2\Bigr)^{-1}\,\bigl\|x g(x)\1_{|x|>R}\bigr\|_{W(L^\infty,\ell^2)}^2 .
        \]
        In particular, $s(g,\Lambda) \le R$ if $g$ vanishes outside $[-R,R]$.
        \item If $\Lambda$ is relatively dense, then $s(g,\Lambda) \ge \frac{\omega_\Lambda}{2}$.
    \end{enumerate}
\end{lemma}

\begin{proof}
    (1) Let $x\in\R$. We split the sum
    \[
        \|tg\|_{\ell^2(x+\Lambda)}^2=\sum_{\lambda}(x+\lambda)^2|g(x+\lambda)|^2 .
    \]
    The points with $|x+\lambda|\le R$ contribute at most $R^2\|g\|_{\ell^2(x+\Lambda)}^2$. By \eqref{eq:amalgam_bound}, the other points contribute at most $D^+_\Lambda(1)\|xg(x)\1_{|x|>R}\|_{W(L^\infty,\ell^2)}^2$. We divide by $\|g\|_{\ell^2(x+\Lambda)}^2 \ge \inf_{x}\|g\|_{\ell^2(x+\Lambda)}^2$.

    (2) Let $\lambda_j<\lambda_{j+1}$ be two consecutive points of $\Lambda$, and let $x = -\frac12\bigl(\lambda_j+\lambda_{j+1}\bigr)$. Then $|x+\lambda| \ge \frac12\bigl(\lambda_{j+1}-\lambda_j\bigr)$ for every $\lambda\in\Lambda$; hence the quotient in \eqref{eq:def_s} is at least $\frac12\bigl(\lambda_{j+1}-\lambda_j\bigr)$. We take the supremum over $j$.
\end{proof}

Theorem \ref{thm:main_frame} below assumes that $\sup_{x}\|g\|_{\ell^2(x+\Lambda)}^2$ is finite, and makes no other assumption on $\Lambda$. The next proposition shows that $\Lambda$ is then relatively separated, as it must be for a Gabor frame \cite{Christensen1999}.

\begin{proposition}\label{prop:Lambda_rel_separated}
    Let $\Lambda\subset\R$ be a discrete set and let $g\in L^2(\R)$, $g\neq0$, be such that
    \[
        \sup_{x\in\R}\|g\|_{\ell^2(x+\Lambda)}^2 < \infty .
    \]
    Then $\Lambda$ is relatively separated.
\end{proposition}

\begin{proof}
    Since $g\neq0$, there is a bounded interval $I$ such that $c\coloneqq\int_I|g(t)|^2\dd t>0$. Let $y\in\R$, and let $J$ be the set of points $t-u$ with $t\in I$ and $u\in[y,y+1)$. It is an interval of length $|I|+1$. If $\lambda\in\Lambda\cap[y,y+1)$, then $J$ contains $I-\lambda$, and therefore
    \[
        \int_J|g(x+\lambda)|^2\dd x \ge \int_{I}|g(t)|^2\dd t = c .
    \]
    We sum over these $\lambda$:
    \[
        c\ \#\bigl(\Lambda\cap[y,y+1)\bigr) \le \int_J\|g\|_{\ell^2(x+\Lambda)}^2\dd x \le \sup_{x\in\R}\|g\|_{\ell^2(x+\Lambda)}^2\,(|I|+1) .
    \]
    Since this holds for every $y$, we obtain
    \[
        D^+_\Lambda(1)\le\frac{1}{c}\,\sup_{x\in\R}\|g\|_{\ell^2(x+\Lambda)}^2\,(|I|+1)<\infty,
    \]
    and $\Lambda$ is relatively separated.
\end{proof}

\subsection{The main theorem}

\begin{theorem}\label{thm:main_frame}
    Let $\Lambda = \{\lambda_n\}_{n\in\Z}$ be a discrete set, and let $\Gamma = \{\gamma_k\}_{k\in\Z}$ be $\delta^\Gamma$-separated and $\omega_\Gamma$-relatively dense. Let $g\in L^2(\R)$ be such that
    \[
        \inf_{x}\|g\|_{\ell^2(x+\Lambda)}^2>0 \quad \text{and} \quad \sup_{x\in\R}\|g\|_{\ell^2(x+\Lambda)}^2 < \infty.
    \]
    If
    \begin{equation}\label{eq:error_threshold}
        2\,\omega_\Gamma\,s(g,\Lambda) < 1,
    \end{equation}
    then $\mathcal{G}(g,\Lambda\times\Gamma)$ is a frame for $L^2(\R)$, with frame bounds given by
    \begin{align*}
        A &= \frac{1}{\omega_\Gamma}\,\inf_{x}\|g\|_{\ell^2(x+\Lambda)}^2\ \mathcal{W}^-\left(2\omega_\Gamma\,s(g,\Lambda)\right),\\
        B &= \frac{1}{\delta^\Gamma}\,\sup_{x}\|g\|_{\ell^2(x+\Lambda)}^2\ \mathcal{W}^+\left(2\omega_\Gamma\,s(g,\Lambda)\right) .
    \end{align*}
\end{theorem}

\begin{proof}
    Theorem \ref{thm:sampling_partition} is stated for one function, but its proof also applies to a sequence $(f_n)_{n\in\Z}$ of functions that are absolutely continuous on every bounded interval, with $f_n'\in L^2(\R)$, $\sum_n\|f_n\|_{L^2}^2<\infty$ and
    \begin{equation}\label{eq:joint_bernstein}
        \sum_{n\in\Z}\|f_n'\|_{L^2}^2 \le 4\pi^2\tau^2\sum_{n\in\Z}\|f_n\|_{L^2}^2 .
    \end{equation}
    The conclusion is then the same, with $\|f\|_{L^2}^2$ replaced by $\sum_n\|f_n\|_{L^2}^2$ and $\int|f|^2\dd\mu$ replaced by $\sum_n\int|f_n|^2\dd\mu$. Indeed, we choose a point $t_{k,n}$ for every $k$ and $n$, we take $X^2=\sum_n\|f_n\|_{L^2}^2$ and $Y^2=\sum_n\|f_n'\|_{L^2}^2$ in the proof of Lemma \ref{lem:sampling_points}, and we sum over $k$ and $n$, with Minkowski's inequality in $\ell^2(\Z\times\Z)$.

    Let $f\in L^2(\R)$. For $n\in\Z$, let $h_n$ be the Fourier transform of $y\mapsto f(y-\lambda_n)\overline{g(y)}$. With the change of variable $y=x+\lambda_n$, for every $\gamma\in\R$,
    \[
        \bigl|\bigl\langle f,\ e^{2\pi i \gamma\,\cdot}\,g(\cdot+\lambda_n) \bigr\rangle\bigr| = \Bigl|\int_\R f(y-\lambda_n)\overline{g(y)}\,e^{-2\pi i\gamma y}\dd y\Bigr| = |h_n(\gamma)| .
    \]
    It is therefore enough to compare $\sum_{n,k\in\Z}|h_n(\gamma_k)|^2$ with $\|f\|_{L^2}^2$.

    By Plancherel's identity and the same change of variable,
    \[
        \sum_{n\in\Z}\|h_n\|_{L^2}^2 = \int_\R|f(x)|^2\sum_{n\in\Z}|g(x+\lambda_n)|^2\dd x ,
    \]
    hence
    \begin{equation}\label{eq:sum_hn}
        \inf_{x}\|g\|_{\ell^2(x+\Lambda)}^2\,\|f\|_{L^2}^2 \le \sum_{n\in\Z}\|h_n\|_{L^2}^2 \le \sup_{x\in\R}\|g\|_{\ell^2(x+\Lambda)}^2\,\|f\|_{L^2}^2 .
    \end{equation}
    In the same way, by the definition of $s(g,\Lambda)$,
    \[
        \begin{aligned}
            \sum_{n\in\Z}\int_\R y^2|f(y-\lambda_n)|^2|g(y)|^2\dd y &= \int_\R|f(x)|^2\sum_{n\in\Z}(x+\lambda_n)^2|g(x+\lambda_n)|^2\dd x \\
            &\le s(g,\Lambda)^2\int_\R|f(x)|^2\sum_{n\in\Z}|g(x+\lambda_n)|^2\dd x \\
            &= s(g,\Lambda)^2\sum_{n\in\Z}\|h_n\|_{L^2}^2 .
        \end{aligned}
    \]
    Consequently, $y\mapsto yf(y-\lambda_n)\overline{g(y)}$ is in $L^2(\R)$. Hence $h_n$ is in the Sobolev space $H^1(\R)$: it is absolutely continuous on bounded intervals, and $h_n'$ is the Fourier transform of $y\mapsto -2\pi i\,yf(y-\lambda_n)\overline{g(y)}$. By Plancherel's identity,
    \[
        \sum_{n\in\Z}\|h_n'\|_{L^2}^2 \le 4\pi^2 s(g,\Lambda)^2\sum_{n\in\Z}\|h_n\|_{L^2}^2 ,
    \]
    which is \eqref{eq:joint_bernstein} with $\tau = s(g,\Lambda)$.

    We apply this version of Theorem \ref{thm:sampling_partition} to the family $(h_n)$, with $\mu=\sum_k\delta_{\gamma_k}$ and the intervals $I_k=\bigl[\frac12\bigl(\gamma_{k-1}+\gamma_k\bigr),\ \frac12\bigl(\gamma_k+\gamma_{k+1}\bigr)\bigr)$, as before Corollary \ref{cor:grochenig_thm4}. Then $\mu(I_k)=1$ and $\delta^\Gamma\le|I_k|\le\omega_\Gamma$, which yields $D^-_\mu(\mathcal{P})\ge\frac{1}{\omega_\Gamma}$ and $D^+_\mu(\mathcal{P})\le\frac{1}{\delta^\Gamma}$. With $\rho_k=|\gamma_k-m_k|$, we have $r\le\frac{\omega_\Gamma}{2}$, and $4\tau r\le2\omega_\Gamma\,s(g,\Lambda)<1$ by \eqref{eq:error_threshold}. We get
    \[
        \begin{aligned}
            \sum_{n,k\in\Z}|h_n(\gamma_k)|^2 &\ge \frac{1}{\omega_\Gamma}\,\mathcal{W}^-\bigl(2\omega_\Gamma\,s(g,\Lambda)\bigr)\sum_{n\in\Z}\|h_n\|_{L^2}^2 ,\\
            \sum_{n,k\in\Z}|h_n(\gamma_k)|^2 &\le \frac{1}{\delta^\Gamma}\,\mathcal{W}^+\bigl(2\omega_\Gamma\,s(g,\Lambda)\bigr)\sum_{n\in\Z}\|h_n\|_{L^2}^2 .
        \end{aligned}
    \]
    Together with \eqref{eq:sum_hn}, this gives the frame bounds.
\end{proof}

By \eqref{eq:def_s}, \eqref{eq:majoration_W} and \eqref{eq:def_W_plus}, Theorem \ref{thm:main_frame} implies Theorem \ref{thm:main_frame_intro}, since $\mathcal{W}^-(x)\ge(1-x)^2$ and $\mathcal{W}^+(x)\le(1+x)^2$.

\begin{remark}\label{rem:gamma_lambda}
    Theorem \ref{thm:main_frame} extends to sets of the form
    \[
        \Delta\coloneqq\{(\lambda_n,\gamma) \,:\, n\in\Z,\ \gamma\in\Gamma_n\},
    \]
    where $\Lambda=\{\lambda_n\}_{n\in\Z}$ is a discrete set and, for each $n\in\Z$, $\Gamma_n=\{\gamma_{n,k}\}_{k\in\Z}\subset\R$ is relatively dense. In the frame bounds, $\delta^\Gamma$ and $\omega_\Gamma$ are replaced by
    \[
        \delta \coloneqq \inf_{n,k\in\Z}\,(\gamma_{n,k+1}-\gamma_{n,k}) \qquad \text{and} \qquad \omega\coloneqq\sup_{n\in\Z}\omega_{\Gamma_n}.
    \]
    There is also a weighted version. Let $w_n>0$, and replace $|g(x+\lambda_n)|^2$ by $w_n|g(x+\lambda_n)|^2$ in the definitions of $\|g\|_{\ell^2(x+\Lambda)}$ and of $s(g,\Lambda)$. If $2\omega\,s(g,\Lambda)<1$, then
    \[
        \begin{aligned}
            \inf_x\|g\|_{\ell^2(x+\Lambda)}^2\,\mathcal{W}^-\bigl(2\omega\,s(g,\Lambda)\bigr)\,\|f\|_{L^2}^2
            &\le\sum_{n,k\in\Z}\frac{w_n}{2}\,(\gamma_{n,k+1}-\gamma_{n,k-1})\,\bigl|\bigl\langle f,\ e^{2\pi i\gamma_{n,k}\,\cdot}\,g(\cdot+\lambda_n)\bigr\rangle\bigr|^2\\
            &\le\sup_x\|g\|_{\ell^2(x+\Lambda)}^2\,\mathcal{W}^+\bigl(2\omega\,s(g,\Lambda)\bigr)\,\|f\|_{L^2}^2.
        \end{aligned}
    \]
    In both cases, the proof is essentially the same as the proof of Theorem \ref{thm:main_frame}. If $g$ vanishes outside $[-\frac L2,\frac L2]$ and $w_n=\frac12(\lambda_{n+1}-\lambda_{n-1})$, then $s(g,\Lambda)\le\frac L2$, the condition reads $\omega<\frac1L$, and we recover Corollary 2 of Gröchenig \cite{Grochenig1993}, with $\mathcal{W}^\mp(L\omega)$ in place of $(1\mp L\omega)^2$.
\end{remark}

The proof of the lower bound does not use the separation of $\Gamma$. Hence, for every relatively dense set $\Gamma$, the lower frame inequality holds with the constant $A$ above. Lemma \ref{lem:bounds_s} gives the following consequence.

\begin{corollary}\label{cor:density}
    Let $\Lambda\subset\R$ be relatively separated and $\omega_\Lambda$-relatively dense, let $\Gamma\subset\R$ be $\omega_\Gamma$-relatively dense, and let $g\in L^2(\R)$ be such that $\inf_{x}\|g\|_{\ell^2(x+\Lambda)}>0$. If $2\,\omega_\Gamma\,s(g,\Lambda)<1$, then $\omega_\Lambda\,\omega_\Gamma<1$ and
    \[
        D^-(\Lambda)\,D^-(\Gamma) > 1 .
    \]
\end{corollary}

\begin{proof}
    By Lemma \ref{lem:bounds_s} (2), $\omega_\Lambda\omega_\Gamma \le 2\omega_\Gamma\,s(g,\Lambda) < 1$. By Lemma \ref{lem:rel_dense_density},
    \[
        D^-(\Lambda)\,D^-(\Gamma) \ge \frac{1}{\omega_\Lambda\omega_\Gamma} > 1,
    \]
    which concludes the proof.
\end{proof}

\begin{remark}
    For a product set,
    \[
        D^-(\Lambda \times \Gamma) \ge D^-(\Lambda) D^-(\Gamma)
    \]
    since a square of side $q$ contains at least $\inf_y \#(\Lambda\cap[y,y+q)) \cdot \inf_y \#(\Gamma\cap[y,y+q))$ points of $\Lambda\times\Gamma$. Consequently, condition \eqref{eq:error_threshold} implies the necessary condition $D^-(\Lambda\times\Gamma) \ge 1$ of Ramanathan and Steger \cite{ramanathan1995}.
\end{remark}

\begin{remark}\label{rem:translation}
    For $\theta\in\R$, the systems $\mathcal{G}(g(\cdot+\theta),\Lambda\times\Gamma)$ and $\mathcal{G}(g,(\Lambda+\theta)\times\Gamma)$ are equal, and the second one is the image of $\mathcal{G}(g,\Lambda\times\Gamma)$ by a translation, up to unimodular factors. Therefore, all three have the same frame bounds. The quantities $\inf_x\|g\|_{\ell^2(x+\Lambda)}^2$ and $\sup_x\|g\|_{\ell^2(x+\Lambda)}^2$ do not change when $g$ is translated, but $s$ does. In Theorem \ref{thm:main_frame}, we may therefore replace $s(g,\Lambda)$ by $s(g(\cdot+\theta),\Lambda)$ for any $\theta\in\R$, and choose $\theta$ so that the mass of $g(\cdot+\theta)$ is centered at the origin.
\end{remark}

\begin{remark}\label{rem:filiation}
    If $g$ vanishes outside an interval of length $L$, we may translate $g$ so that this interval is $[-\frac L2,\frac L2]$; by Remark \ref{rem:translation}, this changes neither $\inf_{x}\|g\|_{\ell^2(x+\Lambda)}^2$ nor the frame bounds. Then $s(g,\Lambda)\le\frac{L}{2}$ by Lemma \ref{lem:bounds_s}(1), and Theorem \ref{thm:main_frame} says that, for $\Gamma$ separated, $\mathcal{G}(g,\Lambda\times\Gamma)$ is a frame as soon as $\omega_\Gamma<\frac1L$ and $\inf_{x}\|g\|_{\ell^2(x+\Lambda)}^2>0$, with
    \[
        A \ge \frac{1}{\omega_\Gamma}\,\mathcal{W}^-(L\omega_\Gamma)\,\inf_{x}\|g\|_{\ell^2(x+\Lambda)}^2 .
    \]
    This is the unweighted form of Corollary 2 of Gröchenig \cite{Grochenig1993}, with $\mathcal{W}^-(L\omega_\Gamma)$ in place of $(1-L\omega_\Gamma)^2$. Two special cases are older: for $\Lambda=a\Z$ and $\Gamma=b\Z$ with $b<\frac1L$, it is the painless construction of Daubechies, Grossmann and Meyer \cite{DaubechiesGrossmannMeyer1986}, and for $\Lambda=a\Z$ and $\Gamma$ a Kadec perturbation of a lattice, it is Theorem 2.3 of Sun and Zhou \cite{SunZhou1999}.
\end{remark}

\begin{remark}\label{rem:sun_zhou}
    Sun and Zhou \cite{SunZhou2001} also use Wirtinger's inequality, for arbitrary sets in $\R^2$. They apply it both in frequency and in time, which requires $g$ and $xg$ to be in $H^1(\R)$ and bounds the gaps of $\Lambda$ by $\pi\|g\|_{L^2}/\|g'\|_{L^2}$. For a product set $\Lambda\times\Gamma$, Theorem \ref{thm:main_frame} applies it only in frequency and keeps the sum over $\Lambda$ exactly; as a consequence, no derivative of $g$ is needed and the gaps of $\Lambda$ are not bounded a priori. Proposition \ref{prop:sun_zhou} gives product sets covered by Theorem \ref{thm:main_frame} but not by \cite{SunZhou2001}.
\end{remark}

\begin{remark}
    For lattices, Theorem \ref{thm:main_frame} is the sufficient condition of Ghosh and Selvan \cite[Theorem 2.4]{GhoshSelvan2025}, with $\mathcal{W}^-$ and $\mathcal{W}^+$ in place of $(1-x)^2$ and $(1+x)^2$. After a Fourier transform, their condition for $\mathcal{G}(\varphi,\alpha\Z\times\beta\Z)$ is \eqref{eq:error_threshold} for the window $\hat\varphi$, with $\Lambda=\beta\Z$ and $\Gamma=\alpha\Z$. Their proof goes through sampling in the shift-invariant space generated by $\varphi$, which requires both sets to be lattices.
\end{remark}

\section{Application to the asymmetric hyperbolic secant}\label{sec:appli_secant}

For the window \eqref{eq:sec_hyperbolic}, the known characterizations require the modulation set to be a lattice: $a\Z\times b\Z$ for Janssen and Strohmer \cite{JANSSEN2002259}, and $\Lambda\times\Z$ for Baranov and Belov \cite{baranov2024} and for Ulanovskii and Zlotnikov \cite{UlanovskiiZlotnikov2025}. The next proposition shows that Theorem \ref{thm:main_frame} applies for every relatively separated and relatively dense set $\Lambda$, and every relatively dense set $\Gamma$ with small gaps.

\begin{proposition}\label{prop:secant}
    Let $g$ be given by \eqref{eq:sec_hyperbolic}, and let $\Lambda$ be relatively separated and relatively dense. Then $\inf_{x}\|g\|_{\ell^2(x+\Lambda)}^2>0$, and $\sup_x\|g\|_{\ell^2(x+\Lambda)}^2$ and $s(g,\Lambda)$ are finite.
\end{proposition}

\begin{proof}
    The function $g$ is continuous and vanishes nowhere. Indeed, $e^{-ct}+e^{dt}=0$ means $e^{(c+d)t}=-1$. This forces $|e^{(c+d)t}|=e^{\operatorname{Re}(c+d)\,t}=1$, hence $t=0$, whereas $e^{0}=1$. For $t\ge1$,
    \[
        |e^{-ct}+e^{dt}| \ge e^{\operatorname{Re} d\, t}-e^{-\operatorname{Re} c\, t} \ge \bigl(1-e^{-\operatorname{Re}(c+d)}\bigr)e^{\operatorname{Re} d\, t},
    \]
    and similarly for $t\le-1$. Since $g$ is bounded on $[-1,1]$, there is $C>0$ such that
    \[
        |g(t)|\le Ce^{-\min(\operatorname{Re}c,\operatorname{Re}d)\,|t|}, \qquad t\in \R.
    \]
    Consequently, $g$ and $xg$ belong to $W(L^\infty,\ell^2)$. Since $g\in W_0$ vanishes nowhere,
    \[
        \inf_{x}\|g\|_{\ell^2(x+\Lambda)}^2>0
    \]
    by Proposition \ref{prop:sigma_rel_dense}. By \eqref{eq:amalgam_bound} and Lemma \ref{lem:bounds_s}(1), $\sup_x\|g\|_{\ell^2(x+\Lambda)}^2$ and $s(g,\Lambda)$ are finite.
\end{proof}

Therefore, for every $\delta^\Gamma$-separated and relatively dense set $\Gamma$ with $\omega_\Gamma<\frac{1}{2s(g,\Lambda)}$, $\mathcal{G}(g,\Lambda\times\Gamma)$ is a frame for $L^2(\R)$, with the frame bounds of Theorem \ref{thm:main_frame}, and $D^-(\Lambda)\,D^-(\Gamma)>1$ by Corollary \ref{cor:density}. This proves Theorem \ref{thm:secant_intro}.

\begin{remark}\label{rem:tau_explicit}
    For $c,d>0$, the number $s(g,\Lambda)$ can be bounded in terms of $c$, $d$ and the gaps of $\Lambda$. If $\Lambda$ is $\delta^\Lambda$-separated and relatively dense, then
    \[
        s(g,\Lambda) \le \min(c,d)^{-1}e^{-1}4\sqrt2\ e^{\max(c,d)\,\omega_\Lambda/2}\,\bigl(1-e^{-\min(c,d)\,\delta^\Lambda}\bigr)^{-1/2} .
    \]

    This bound is far from the true value. For the set of Example \ref{ex:secant_union}, it gives $25.4$, while $s\le0.8452$.

    For complex parameters $c,d$, we also have a bound on $s(g,\Lambda)$ in terms of $c$, $d$ and the gaps of $\Lambda$.
\end{remark}

\begin{remark}\label{rem:gaussian}
    The proof of Proposition \ref{prop:secant} only uses that $g$ is continuous, vanishes nowhere, and that $g$ and $tg$ belong to $W(L^\infty,\ell^2)$. It therefore also applies to the Gaussian $g(t)=e^{-\pi t^2}$. For every relatively separated and relatively dense set $\Lambda$, and every separated set $\Gamma$ with $\omega_\Gamma<1/(2s(g,\Lambda))$, Theorem \ref{thm:main_frame} gives explicit frame bounds for $\mathcal{G}(g,\Lambda\times\Gamma)$. When $\Lambda\times\Gamma$ is separated, the characterization of Lyubarskii and Seip \cite{Lyubarskii1992, Seip1992} already shows that $\mathcal{G}(g,\Lambda\times\Gamma)$ is a frame, but it gives no frame bounds.
\end{remark}

\begin{example}\label{ex:secant_jitter}
    Let $c=1$, $d=4$, and let
    \[
        \Lambda=\{n+u_n\}_{n\in\Z} \quad\text{and}\quad \Gamma=\{0.2\,k+v_k\}_{k\in\Z}, \qquad\text{with } |u_n|\le0.1 \text{ and } |v_k|\le0.05 .
    \]
    These sets are separated and relatively dense. The set $\Lambda$ is $0.8$-separated and $\omega_\Lambda\le1.2$, and the set $\Gamma$ is $0.1$-separated and $\omega_\Gamma\le0.3$. For all such perturbations, 
    \[
        \inf_{x}\|g\|_{\ell^2(x+\Lambda)}^2\ge0.2479, \quad \sup_{x}\|g\|_{\ell^2(x+\Lambda)}^2\le0.5153 \quad \text{and} \quad s\le0.8235,
    \]
    for the window $g(\cdot+\theta)$ with $\theta=-0.51$ (Remark \ref{rem:translation}). Hence $\mathcal{G}(g,\Lambda\times\Gamma)$ is a frame for $L^2(\R)$, with frame bounds $A\ge0.232$ and $B\le10.81$.
\end{example}

\begin{example}\label{ex:secant_union}
    Let $c=3$, $d=4$ and
    \[
        \Lambda \coloneqq \tfrac95\Z\cup\Bigl(\tfrac95\Z+\tfrac15\Bigr).
    \]
    Consecutive points of $\Lambda$ are alternately at distance $\frac15$ and $\frac85$; thus $\omega_\Lambda=\frac85$. Since $\Lambda$ is $\frac95$-periodic, the quantities $\inf_{x}\|g\|_{\ell^2(x+\Lambda)}^2$, $\sup_{x}\|g\|_{\ell^2(x+\Lambda)}^2$ and $s(g,\Lambda)$ can be computed on one period: 
    \[
        \inf_{x}\|g\|_{\ell^2(x+\Lambda)}^2\ge0.01023, \quad \sup_{x}\|g\|_{\ell^2(x+\Lambda)}^2\le0.4543
    \]
    and for the window $g(\cdot-0.13)$ (Remark \ref{rem:translation}),
    \[
        s\le0.8452.
    \]
    Therefore $\mathcal{G}(g,\Lambda\times\Gamma)$ is a frame for $L^2(\R)$ for every separated set $\Gamma$ with $\omega_\Gamma\le0.59$; for $\omega_\Gamma=0.4$, the frame bounds are $A\ge0.00305$ and $B\le1.19/\delta^\Gamma$. Since $\Gamma$ is arbitrary, the theorem of Baranov and Belov \cite{baranov2024}, which requires $\Gamma$ to be a lattice, does not apply.
\end{example}

Theorem \ref{thm:main_frame} covers Example \ref{ex:secant_union}. We now show that the theorem of Sun and Zhou \cite{SunZhou2001} does not. Sun and Zhou consider the systems $\{e^{ib_nx}g(x-a_n)\}_{n\in\Z}$, where $\{(a_n,b_n)\}_{n\in\Z}$ is a subset of $\R^2$. For $a,b>0$, this set is called \emph{$(a,b)$-dense} if the rectangles of size $a\times b$ centered at its points cover the plane:
\[
    \bigcup_{n\in\Z}\Bigl[a_n-\frac a2,\ a_n+\frac a2\Bigr]\times\Bigl[b_n-\frac b2,\ b_n+\frac b2\Bigr]=\R^2 .
\]

Sun and Zhou \cite[Theorem 2.8 and the remark after it]{SunZhou2001} proved the following. Assume that $g$ and $xg$ belong to the Sobolev space $H^1(\R)$, and let $a,b>0$ be such that
\[
    \frac{2a}{\pi}\|g'\|_{L^2}+\frac{b}{\pi}\|xg\|_{L^2}+\frac{2ab}{\pi^2}\|xg'\|_{L^2}<\|g\|_{L^2}
\]
or
\begin{equation}\label{eq:sun_zhou}
    \frac{a}{\pi}\|g'\|_{L^2}+\frac{2b}{\pi}\|xg\|_{L^2}+\frac{2ab}{\pi^2}\|xg'\|_{L^2}<\|g\|_{L^2} .
\end{equation}
Then $\{e^{ib_nx}g(x-a_n)\}_{n\in\Z}$ is a frame for $L^2(\R)$ for every relatively separated and $(a,b)$-dense set $\{(a_n,b_n)\}_{n\in\Z}$.

Our system $\mathcal{G}(g,\Lambda\times\Gamma)$ is of this form: the function $e^{2\pi i\gamma x}g(x+\lambda)$ corresponds to $a_n=-\lambda$ and $b_n=2\pi\gamma$; thus the set $\{(a_n,b_n)\}$ is $(-\Lambda)\times2\pi\Gamma$. The next proposition shows that, for the window \eqref{eq:sec_hyperbolic}, the theorem of Sun and Zhou cannot be used when $\Lambda$ has a large gap. In its proof we use Euler's Beta function
\[
    \beta(u,v)\coloneqq\int_0^1t^{u-1}(1-t)^{v-1}\dd t=\int_0^\infty\frac{y^{u-1}}{(1+y)^{u+v}}\dd y, \qquad u,v>0,
\]
and the relations $\beta(u+1,v)=\frac{u}{u+v}\beta(u,v)$ and $\beta(u,v+1)=\frac{v}{u+v}\beta(u,v)$.

\begin{proposition}\label{prop:sun_zhou}
    Let $c,d>0$, let $g$ be given by \eqref{eq:sec_hyperbolic}, and let $\Lambda$ be relatively dense with
    \[
        \omega_\Lambda \ge \pi\sqrt{\frac{3}{cd}} .
    \]
    Let $\Gamma\subset\R$. Then there are no $a,b>0$ such that $(-\Lambda)\times2\pi\Gamma$ is $(a,b)$-dense and \eqref{eq:sun_zhou} holds.
\end{proposition}

\begin{proof}
    Let $a,b>0$ be such that $(-\Lambda)\times2\pi\Gamma$ is $(a,b)$-dense. We first show that $a\ge\omega_\Lambda$. Take two consecutive points of $-\Lambda$, at distance $\ell$, and let $t$ be their midpoint. The point $(t,0)$ lies in a rectangle centered at a point $(a_n,b_n)$ with $a_n\in-\Lambda$, hence $|t-a_n|\le\frac a2$. But every point of $-\Lambda$ is at distance at least $\frac\ell2$ from $t$. Hence $a\ge\ell$, and $a\ge\omega_\Lambda$.

    All the terms in \eqref{eq:sun_zhou} are non-negative. Hence, if one of the two inequalities holds, then $\frac{a}{\pi}\|g'\|_{L^2}<\|g\|_{L^2}$, and therefore
    \[
        \frac{\omega_\Lambda}{\pi}\|g'\|_{L^2}<\|g\|_{L^2} .
    \]
    We now prove that
    \begin{equation}\label{eq:norm_g_prime}
        \|g'\|_{L^2}^2=\frac{cd}{3}\,\|g\|_{L^2}^2 .
    \end{equation}
    With \eqref{eq:norm_g_prime}, the previous inequality reads $\omega_\Lambda<\pi\sqrt{\frac{3}{cd}}$, which contradicts the assumption on $\Lambda$.

    Let $y=e^{(c+d)x}$, $p=\frac{2c}{c+d}$ and $q=\frac{2d}{c+d}$, so that $p+q=2$. Then
    \[
        g(x)^2=\frac{y^p}{(1+y)^2} \qquad\text{and}\qquad g'(x)=g(x)\,\frac{c-dy}{1+y} .
    \]
    The change of variable $y=e^{(c+d)x}$ gives
    \[
        \|g\|_{L^2}^2=\frac{\beta(p,q)}{c+d}
        \qquad\text{and}\qquad
        \|g'\|_{L^2}^2=\frac{1}{c+d}\,\bigl(c^2\beta(p,q+2)-2cd\,\beta(p+1,q+1)+d^2\beta(p+2,q)\bigr) .
    \]
    Since $p+q=2$, the two relations above give $\beta(p,q+2)=\frac{q(q+1)}{6}\beta(p,q)$, $\beta(p+1,q+1)=\frac{pq}{6}\beta(p,q)$ and $\beta(p+2,q)=\frac{p(p+1)}{6}\beta(p,q)$. Finally,
    \[
        c^2q(q+1)-2cd\,pq+d^2p(p+1)=2cd ,
    \]
    and \eqref{eq:norm_g_prime} follows.
\end{proof}

For the set $\Lambda$ of Example \ref{ex:secant_union}, we have $c=3$, $d=4$ and 
\[
    \omega_\Lambda=\frac85\ge\frac\pi2=\pi\sqrt{\frac{3}{cd}}.
\]
Consequently, the theorem of Sun and Zhou does not apply to $\Lambda\times\Gamma$, whatever $\Gamma$ is, while Theorem \ref{thm:main_frame} applies as soon as $\omega_\Gamma\le0.59$. More generally, by Proposition \ref{prop:secant}, Theorem \ref{thm:main_frame} applies to all the sets $\Lambda$ of Proposition \ref{prop:sun_zhou}, as soon as the gaps of $\Gamma$ are small enough.

\section*{Acknowledgments}

This work is part of my PhD thesis, under the supervision of Philippe Jaming and Karim Kellay. It was supported by the ANR project ANR-24-CE40-5470. I thank Alexander Borichev for suggesting the example of a union of translates of a lattice (Example \ref{ex:secant_union}), and Joaquim Ortega-Cerdà for pointing me to \cite{Lindholm2000}.

\section*{Declaration}

The author used Claude (Anthropic) during the preparation of this paper. It was used for language polishing, to search for references, and to help write the Python code for the numerical computations of Section \ref{sec:appli_secant}. The author checked every reference against the original paper, and checked and ran the code himself.

All mathematical statements and their proofs were developed solely by the author, without any assistance from artificial intelligence.

The author takes full responsibility for the content of this paper.

\end{document}